\documentclass[12pt]{amsart}
\usepackage[utf8]{inputenc}
\usepackage[T1]{fontenc}
\usepackage[english]{babel}
\usepackage{amsmath,amssymb}
\usepackage{etoolbox}
\usepackage[hidelinks]{hyperref}

\newlength{\statementpreskip}
\newtheoremstyle{result}
  {\statementpreskip}{}{\itshape}{0pt}{\bfseries}{.}{5pt plus 1pt minus 1pt}
  {\thmname{#1}\thmnumber{ #2}\thmnote{ (#3)}}
\newtheoremstyle{statement}
  {\statementpreskip}{}{\normalfont}{0pt}{\bfseries}{.}{5pt plus 1pt minus 1pt}
  {\thmname{#1}\thmnumber{ #2}\thmnote{ (#3)}}
\theoremstyle{result}
\newtheorem{theor}{Theorem}[section]
\newtheorem{corol}[theor]{Corollary}
\newtheorem{lemma}[theor]{Lemma}
\newtheorem{prop}[theor]{Proposition}
\theoremstyle{statement}
\newtheorem{dfn}[theor]{Definition}
\newtheorem{example}[theor]{Example}
\newtheorem{rema}[theor]{Remark}

\renewcommand{\abstractname}{Abstract}
\makeatletter
\patchcmd{\subsection}{-.5em}{.25\linespacing}
  {}{\PackageError{article}{Could not place subsection headings on their own line}{}}
\patchcmd{\abstract}
  {\item[\hskip\labelsep\scshape\abstractname.]}
  {\item[]\noindent\makebox[\linewidth][c]{\scshape\abstractname}\par\nobreak\smallskip\noindent}
  {}{\PackageError{article}{Could not center the abstract heading}{}}
\makeatother
\newcommand{\real}{\mathbb R}
\newcommand{\mink}{\real_1^4}
\newcommand{\dS}{\mathbb S_1^3(1)}
\newcommand{\base}{\mathbb S^2}
\newcommand{\rest}{\mathbb E^3(\partial_0)}
\newcommand{\lpr}[2]{\langle #1,#2\rangle}

\newcommand{\tr}{\operatorname{tr}}
\newcommand{\rank}{\operatorname{rank}}
\newcommand{\sech}{\operatorname{sech}}
\newcommand{\arsinh}{\operatorname{arsinh}}
\newcommand{\II}{\mathit{II}}
\newcommand{\pr}{\operatorname{Pr}_0}

\makeatletter
\g@addto@macro\@setauthors{%
\par\vspace{0.5cm}
\centerline{\small Universidade de São Paulo, Departamento de Matemática - IME}
\centerline{\small CEP: 05508-090. São Paulo, Brazil}}
\makeatother

\begin{document}
\title[]{Geodesic projection of timelike surfaces in de Sitter space}
\author{Murilo A. Barroso}
\thanks{Corresponding author: \ murilobarrosousp@gmail.com (Murilo A. Barroso)}
\date{}
\begin{abstract}In this article, we study timelike surfaces in de Sitter space $\mathbb S^3_1(1)\subset\mathbb R^4_1$ via the timelike geodesic projection onto the unit sphere $\mathbb S^2$. We use a warped product parametrization of de Sitter space that yields a foliation by umbilic spheres orthogonal to timelike geodesics. The projected image of a surface is the union of the projections of the curves in which it intersects these leaves. In null coordinates, we express minimality as a system for the evolution function and the projection of the immersion. Where the projection has rank two, minimality reduces to a single scalar equation. Where it has rank one, the projection is locally a regular curve on the sphere, and the surface is minimal if and only if this curve is a geodesic of $\mathbb S^2$, in which case the surface is totally geodesic. Consequently, the geodesic projection of a minimal surface that is not totally geodesic has nonempty interior.
We also prove that the projected null directions of a minimal timelike surface cannot be orthogonal on any open set.
\end{abstract}
\maketitle
\markboth{Geodesic Projection of Timelike Surfaces in de Sitter Space}%
         {Geodesic Projection of Timelike Surfaces in de Sitter Space}


\section{Introduction}
\label{sec:introducao}

The study of timelike or Lorentzian  surfaces in spaces of constant curvature is part of the broader problem of understanding how the intrinsic geometry of a surface relates to its immersion in the ambient space.
A timelike surface has two distinct null directions at each point. These directions give rise to local null coordinates, which we use to express minimality in terms of the geodesic projection.
Minkowski space $\mathbb{R}^3_1$, de Sitter space $\mathbb{S}^3_1(1)$, and anti-de Sitter space $\mathbb{H}^3_1(-1)$ provide models of zero, positive, and negative constant curvature, respectively, and are natural settings for the study of isometric immersions, mean curvature, and minimal surfaces in Lorentzian geometry~\cite{ONeill1983}.

Among the contributions to this theory are the work of Graves and Nomizu~\cite{GravesNomizu1978} on isometric immersions of Lorentzian space forms and the work of Dajczer and Nomizu~\cite{DajczerNomizu1981} on isometric immersions of Lorentzian and Euclidean planes in de Sitter space $\mathbb{S}^3_1(1) \subset \mathbb{R}^4_1$ and anti-de Sitter space $\mathbb{H}^3_1(-1) \subset \mathbb{R}^4_2$.

Izumiya and Tari~\cite{IzumiyaTari2010} study families of projections along geodesics in $\mathbb S^3_1(1)$ and relate their singularities to the extrinsic geometry of the surfaces. Dussan, Franco Filho, and Magid~\cite{DFM2022} use null coordinates and the stereographic projection of null directions to represent minimal surfaces in terms of functions of a complex variable.

We fix a member of the family of timelike geodesic projections of Izumiya and Tari~\cite{IzumiyaTari2010}, determined by a unit timelike vector $\partial_0$. Its target is the unit sphere in the orthogonal complement of $\partial_0$. We use this fixed projection to study how minimality constrains the rank, image, and projected null directions of a timelike surface. Using the decomposition of de Sitter space~\cite{ONeill1983}, we write a timelike immersion $f$ as
\begingroup
\setlength{\abovedisplayskip}{6pt}
\setlength{\belowdisplayskip}{6pt}
\setlength{\abovedisplayshortskip}{4pt}
\setlength{\belowdisplayshortskip}{4pt}
\[
f(x,y)=\sinh\varphi(x,y)\,\partial_0+\cosh\varphi(x,y)\,n(x,y).
\]
Here $n$ is the projection of the immersion and $\varphi$ is the evolution function along the timelike fibers. The image of $n$ is the union of the projections of the curves in which the surface meets the spherical leaves.

In null coordinates, we express minimality as a system for the pair $(\varphi,n)$. On a region where the projection has rank two, a timelike immersion in null coordinates is minimal precisely when its evolution function satisfies the scalar equation
\[
\varphi_{xy}=-\sinh\varphi\cosh\varphi\,g_{12}(n).
\]
\endgroup
On a region where the projection has rank one, the scalar equation holds automatically. There the surface is generated by the timelike geodesics over a curve $\gamma$ in the unit sphere. The surface is minimal precisely when $\gamma$ is a geodesic, in which case it is totally geodesic. The resulting rigidity theorem shows that a minimal timelike surface that is not totally geodesic has a projected image with nonempty interior. We also prove that the projected null directions of a minimal surface cannot be orthogonal on an open set, since the projected metric would have curvature $2$, whereas the unit sphere has curvature $1$. Finally, we compute the projection of a flat minimal hyperbolic cylinder and exhibit a fold along its rank-one curve.

The paper is organized as follows. Section~\ref{sec:preliminares} collects the preliminaries on timelike surfaces in $\mathbb{S}^3_1(1)$ and null coordinates. Section~\ref{sec:esfera-base} presents the geodesic projection and the metric decomposition of de Sitter space. In Section~\ref{sec:representacao}, we describe the geodesic representation and the reconstruction of timelike surfaces and study the rank of the projection. Section~\ref{sec:minimalidade} gives the minimal surface system, the minimality criteria in regions of rank two and rank one, the rigidity theorem, and the obstruction to orthogonality. Section~\ref{sec:exemplos} illustrates these results.

\section{Preliminaries}
\label{sec:preliminares}

Minkowski space $\mathbb{R}^4_1$ is the real vector space $\mathbb{R}^4$ with its standard topology, equipped with the Lorentzian metric of signature $(-,+,+,+)$.

In the standard coordinates $(x^0,x^1,x^2,x^3)$, the metric is given by
\[
ds^2=-(dx^0)^2+(dx^1)^2+(dx^2)^2+(dx^3)^2.
\]
For $p=(a,b,c,d)$ and $q=(t,x,y,z)$, the associated inner product is
\[
\langle p,q\rangle=-at+bx+cy+dz.
\]
A vector $v\in\mathbb{R}^4_1$ is \emph{spacelike} if $\langle v,v\rangle>0$ or $v=0$, \emph{timelike} if $\langle v,v\rangle<0$, and \emph{null} if $\langle v,v\rangle=0$ and $v\neq0$. The same terminology applies to curves and surfaces according to the causal character of their tangent vectors or the induced metric. We denote the standard basis vectors by $ \{\partial_0,\partial_1,\partial_2,\partial_3 \}$ with $\partial_0=(1,0,0,0)$. The rest space associated with this unit timelike vector is $\rest=[\partial_0]^\perp$, a three-dimensional Euclidean space with the induced metric. We orient $\rest$ by $\partial_1,\partial_2,\partial_3$ and denote by $\times$ the corresponding cross product.

De Sitter space is the central hyperquadric
\[
\mathbb{S}^3_1(1)=\{p=(a,b,c,d)\in\mathbb{R}^4_1:-a^2+b^2+c^2+d^2=1\}.
\]
With the induced metric, $\mathbb{S}^3_1(1)$ is a Lorentzian manifold of constant sectional curvature $1$.

Let $U\subset\mathbb{R}^2$ be a connected open set with coordinates $(x,y)$. A parametrized surface $S=(U,f)$ in $\mathbb{S}^3_1(1)$ is given by a smooth immersion $f:U\subset\mathbb{R}^2 \to\mathbb{R}^4_1$ satisfying $\langle f(u,v),f(u,v)\rangle=1$ for each $(u,v)\in U$. Its first fundamental form is
\[
ds^2(f)=g_{11}(f)\,dx^2+2g_{12}(f)\,dx\,dy+g_{22}(f)\,dy^2,
\]
where $g_{11}(f)=\langle f_x,f_x\rangle$, $g_{12}(f)=\langle f_x,f_y\rangle$, and $g_{22}(f)=\langle f_y,f_y\rangle$. The surface is \emph{timelike} when
\[
g_{11}(f)g_{22}(f)-g_{12}(f)^2<0,
\]
throughout the domain.

\begin{dfn}\label{def:nulas}
The coordinates $(x,y)$ of a timelike surface $S=(U,f)$ are \emph{null} or \emph{isotropic} when
\[
g_{11}(f)=g_{22}(f)=0,\quad g_{12}(f)\ne0.
\]
In these coordinates, $ds^2(f)=2g_{12}(f)\,dx\,dy$.
\end{dfn}

The condition $g_{12}(f)\neq0$ is automatic, since the surface is timelike. Every timelike surface admits null coordinates in a neighborhood of each of its points: at each point the tangent plane contains exactly two null directions, and the two resulting line fields can be integrated simultaneously~\cite{Weinstein1996}. Throughout the paper, null coordinates are used locally.

For a timelike surface, we locally choose a unit spacelike normal field $N$ along $f$, tangent to $\mathbb{S}^3_1(1) \subset \mathbb{R}^4_1$. Thus,
\[
\langle N,N\rangle=1,\quad
\langle N,f\rangle=\langle N,f_x\rangle=\langle N,f_y\rangle=0.
\]
Writing the indices $1,2$ for the variables $x,y$, the coefficients of the second fundamental form are $h_{ij}(f)=\langle f_{ij},N\rangle$, so
\[
\II(f)=h_{11}(f)\,dx^2+2h_{12}(f)\,dx\,dy+h_{22}(f)\,dy^2.
\]
Here $f_{ij}$ denotes the derivative in $\mathbb{R}^4_1$. Since $N$ is orthogonal to $f$, the component of $f_{ij}$ normal to $\mathbb{S}^3_1(1)$ does not contribute, and $h_{ij}$ coincides with the second fundamental form of $f$ as a surface in $\mathbb{S}^3_1(1)$. The matrix of the shape operator is $[h^{i}_{j}]=[g_{ij}]^{-1}[h_{ij}]$. The mean curvature $H(f)$ and Gaussian curvature $K(f)$ are given by
\[
H(f)=\tfrac12\tr[h^{i}_{j}]\quad  \text{and} \quad K(f)=1+\det[h^{i}_{j}],
\]
the latter being the Gauss equation for a surface with spacelike normal in a space of constant curvature $1$. The sign of $H(f)$ depends on the choice of $N$, but the condition $H(f)=0$ does not. The surface is minimal when $H(f)=0$ and totally geodesic when $[h_{ij}]=0$.

In null coordinates, the Gauss formula for the mixed derivative takes the form used in~\cite{DFM2022}
\begin{equation}\label{eq:gauss}
f_{xy}=-g_{12}(f)f+h_{12}N.
\end{equation}
Indeed, differentiating $\langle f_x,f_x\rangle=0$ with respect to $y$ and $\langle f_y,f_y\rangle=0$ with respect to $x$ shows that $f_{xy}$ is orthogonal to the tangent plane. Differentiating $\langle f_x,f\rangle=0$ with respect to $y$ gives $\langle f_{xy},f\rangle=-g_{12}(f)$. In these coordinates, the mean curvature is given by
\begin{equation}\label{eq:H-nulo}
H(f)=\frac{h_{12}}{g_{12}(f)}.
\end{equation}

Finally, let $\gamma$ be a curve in $\base$ parametrized by arc length. The vector $\gamma\times\gamma'$ is a unit vector in $\rest$, tangent to $\base$ and orthogonal to $\gamma'$, and the \emph{signed geodesic curvature} of $\gamma$ is defined by
\[
\gamma''=-\gamma+k_g\,\gamma\times\gamma'.
\]
The curve $\gamma$ is a geodesic of $\base$ if and only if $k_g=0$.

\section{Timelike geodesic projection}
\label{sec:esfera-base}

Using the orthogonal decomposition
\[
\mink=[\partial_0]\oplus\rest,
\]
we identify the unit sphere of the rest space with
$\base=\rest\cap\dS$, where $\rest=[\partial_1,\partial_2,\partial_3]$.
If $p=p^0\partial_0+q\in\dS$, with $q\in\rest$, then
$\lpr{q}{q}=1+(p^0)^2$. Thus, using O'Neill's decomposition of hyperquadrics~\cite{ONeill1983}, we write
$p=p^0\partial_0+\sqrt{1+(p^0)^2}\,n$ with $n\in\base$.
The change of variable $p^0=\sinh r$ gives the following parametrization.

\begin{prop}\label{prop:produto}
\setlength{\abovedisplayskip}{6pt plus 2pt minus 2pt}
\setlength{\belowdisplayskip}{6pt plus 2pt minus 2pt}
\setlength{\abovedisplayshortskip}{3pt plus 2pt}
\setlength{\belowdisplayshortskip}{4pt plus 2pt minus 1pt}
The map $\Phi:\real\times\base\longrightarrow\dS$ given by
\begin{equation}\label{eq:produto}
\Phi(r,n)=\sinh r\,\partial_0+\cosh r\,n,
\end{equation}
is a diffeomorphism. Its inverse is $\Phi^{-1}(p)=(r(p),\pr(p))$ with $r(p)=\arsinh(p^0)$ and $\pr(p)=\dfrac{p-p^0\partial_0}{\sqrt{1+(p^0)^2}}$.

For each $n\in\base$, the curve $\gamma_n(r)=\Phi(r,n)$ is a complete timelike geodesic parametrized by proper time, with $\gamma_n(0)=n$ and $\gamma_n'(0)=\partial_0$.
\end{prop}

We call the map $\pr$ the \emph{ambient timelike geodesic projection} and $r$ the \emph{evolution parameter}. Each point $p\in\mathbb{S}^3_1(1)$ lies on exactly one of the geodesics $\gamma_n$, and this geodesic meets $\base$ orthogonally at $n=\pr(p)$. Thus $\pr(p)$ is the foot on $\base$ of the timelike geodesic through $p$ orthogonal to $\base$.

The fiber $\pr^{-1}(n)$ is the image of $\gamma_n$, the branch of the intersection of the plane $\operatorname{span}\{\partial_0,n\}$ with $\mathbb{S}^3_1(1)$ that contains $n$. The other branch is the fiber over $-n$. We call $\base$ the \emph{base sphere of the projection}.

\begin{prop}\label{prop:metrica-ambiente}
Let $\sigma$ be the induced metric on $\base$. In the parametrization \eqref{eq:produto}, the metric on $\mathbb{S}^3_1(1)\subset\mathbb{R}^4_1$ satisfies
\begin{equation}\label{eq:warped}
\Phi^*g_{\dS}=-dr^2+\cosh^2 r\,\sigma.
\end{equation}
For each $r_0\in\real$, the slice
\[
S_{r_0}=\{\sinh r_0\,\partial_0+\cosh r_0\,n:n\in\base\},
\]
is a Euclidean sphere of radius $\cosh r_0$ contained in the hyperplane $p^0=\sinh r_0$. These slices are umbilic spacelike surfaces in $\dS$ and form a foliation orthogonal to the fibers of the projection. In particular, $S_0=\base$ is totally geodesic.
\end{prop}

In a spherical coordinate chart $(\phi,\theta)$ on the unit sphere, the local expression for $\Phi$ is
\[
F(r,\phi,\theta)
=\Phi(r,n(\phi,\theta))
=\sinh r\,\partial_0+\cosh r\,n(\phi,\theta).
\]
Fixing $r=r_0$ parametrizes the portion of the leaf $S_{r_0}$ covered by the chart. Fixing $(\phi,\theta)$ and varying $r$ describes the timelike geodesic that meets this leaf orthogonally.

\section{Timelike surfaces in null coordinates}
\label{sec:representacao}

\subsection{The evolution function and the projection of the immersion}

The projection onto the unit sphere and the evolution parameter determine the position of each point of the surface in de Sitter space.

Let $f:U\subset\real^2\to\dS$ be a timelike immersion. By Proposition~\ref{prop:produto}, the map $\Phi^{-1}\circ f=(\varphi,n)$ uniquely determines the smooth functions
\[
\varphi=\arsinh(f^0):U\to\real \quad \text{and} \quad n=\pr\circ f:U\to\base.
\]
Thus, in coordinates $(x,y)$ on $U$, the immersion can be written as
\begin{equation}\label{eq:superficie}
f(x,y)=\sinh\varphi(x,y)\,\partial_0+\cosh\varphi(x,y)\,n(x,y).
\end{equation}
We call $\varphi$ the \emph{evolution function of the surface relative to $\partial_0$} and $n$ the \emph{projection of the immersion}.

\begin{rema}\label{prop:secoes-projetadas}
Let $f:U\subset\real^2\to\dS$ be a timelike immersion. For each $r_0\in\varphi(U)$, the level set $\varphi^{-1}(r_0)$ is a one-dimensional submanifold of $U$, and the restriction of $f$ to that level set is an immersion into the leaf $S_{r_0}$. Denoting the image of this restriction by
\[
C_{r_0}=f\bigl(\varphi^{-1}(r_0)\bigr)=f(U)\cap S_{r_0},
\]
we have
\[
n(U)=\bigcup_{r_0\in\varphi(U)}\pr(C_{r_0}).
\]
\end{rema}

We denote the coefficients of the tensor $n^*\sigma$ by
\[
g_{11}(n)=\lpr{n_x}{n_x},\quad
g_{12}(n)=\lpr{n_x}{n_y} \quad \text{and} \quad
g_{22}(n)=\lpr{n_y}{n_y}.
\]
The tensor $n^*\sigma$ is degenerate at points where $dn$ drops rank.

\begin{lemma}\label{lem:primeira-forma}
The first fundamental form of the immersion \eqref{eq:superficie} is
\begin{equation}\label{eq:primeira-forma}
ds^2(f)=-d\varphi^2+\cosh^2\varphi\,n^*\sigma.
\end{equation}
The coordinates $(x,y)$ are null if and only if
\begin{equation}\label{eq:sistema-nulo}
\varphi_x^2=\cosh^2\varphi\,g_{11}(n),\quad
\varphi_y^2=\cosh^2\varphi\,g_{22}(n),
\end{equation}
and
\begin{equation}\label{eq:coef-misto}
g_{12}(f)=-\varphi_x\varphi_y+\cosh^2\varphi\,g_{12}(n)\ne0.
\end{equation}
In null coordinates, $\varphi_x$ and $\varphi_y$ never vanish.
\end{lemma}
\begin{proof}
Since $f=\Phi\circ(\varphi,n)$, expression \eqref{eq:primeira-forma} follows by pulling back the metric \eqref{eq:warped} by the map $(\varphi,n)$. Evaluating the first fundamental form on the coordinate vectors gives conditions \eqref{eq:sistema-nulo} and \eqref{eq:coef-misto} in Definition~\ref{def:nulas}.

To see that the derivatives do not vanish, write
\[
f_x=\varphi_x\tau+\cosh\varphi\,n_x,\quad
f_y=\varphi_y\tau+\cosh\varphi\,n_y \quad \text{and} \quad
\tau=\cosh\varphi\,\partial_0+\sinh\varphi\,n.
\]
If $\varphi_x=0$, the first equality in \eqref{eq:sistema-nulo} gives $n_x=0$ because the metric on $\rest$ is positive definite. This would imply $f_x=0$, contrary to the immersion hypothesis. The same argument applies to $\varphi_y$.
\end{proof}

\subsection{Reconstruction from projection data}

The nullity conditions and the nonvanishing of the mixed coefficient allow us to reconstruct a timelike immersion from the projection of the immersion and the evolution function.

\begin{corol}\label{cor:reconstrucao}
Let $n:U\to\base$ and $\varphi:U\to\real$ be smooth maps satisfying \eqref{eq:sistema-nulo}. If the mixed coefficient in \eqref{eq:coef-misto} does not vanish, then formula \eqref{eq:superficie} defines a timelike immersion in null coordinates.
\end{corol}
\begin{proof}
The map $f=\Phi\circ(\varphi,n)$ takes values in $\dS$. By hypothesis, the pullback metric is
\[
f^*g_{\dS}=2g_{12}(f)\,dx\,dy.
\]
Its determinant in the coordinates $(x,y)$ is $-g_{12}(f)^2<0$. The pullback metric is therefore nondegenerate and Lorentzian. Consequently, $df$ is injective, and $f$ is a timelike immersion with null coordinates $(x,y)$.
\end{proof}

\subsection{Rank of the geodesic projection}
\label{sec:posto}

Since $n=\pr\circ f$, we have $dn=d\pr\circ df$. The map $df$ is injective and $\ker d\pr$ is the tangent line to the fiber, so at each point
\[
\rank dn=2-\dim\bigl(df(T_pU)\cap\ker d\pr\bigr).
\]
Hence the rank of $dn$ is one when this line lies in the tangent plane of the immersion and two when it is transverse to that plane. In particular, the tensor $n^*\sigma$ is degenerate exactly at the points where $\rank dn=1$. We call an open set on which $\rank dn=2$ a \emph{region of regular projection} and an open set on which $\rank dn=1$ a \emph{rank-one region}.

The fiber through $f(p)$ lies in the plane spanned by $f(p)$ and $\partial_0$. Since the unit normal $N(p)$ is orthogonal to $f(p)$, the fiber is tangent to the surface at $p$ precisely when $\langle N(p),\partial_0\rangle=0$.

\begin{lemma}\label{lem:normal-temporal}
Let $N$ be a unit spacelike normal to the immersion $f:U\subset\real^2\to\mathbb{S}^3_1(1)$ and denote by
\[
N^0=-\langle N,\partial_0\rangle,
\]
its temporal component. Then, at each point, $\rank dn=2$ if and only if $N^0\ne0$.
\end{lemma}
\begin{proof}
If $N^0=0$, then $N\in\rest$. Since $N$ is orthogonal to $f$, representation \eqref{eq:superficie} implies that $N$ is orthogonal to $n$. Its orthogonality to $f_x$ and $f_y$ also implies that it is orthogonal to $n_x$ and $n_y$. If $dn$ had rank two, $n,n_x,n_y$ would form a basis of $\rest$, which would imply $N=0$.

Conversely, if $dn$ has rank one, choose a unit vector $B\in\rest$ orthogonal to $n$ and to the line $\operatorname{im}dn$. By representation \eqref{eq:superficie}, $B$ is orthogonal to $f,f_x,f_y$. Thus $N=\pm B$ and hence $N^0=0$.
\end{proof}

In null coordinates, the induced metric and the first derivatives of the evolution function determine where the projection drops rank. Thus the rank can be tested without computing the derivatives of the projected map $n$ directly.

\begin{lemma}\label{lem:determinante}
For a timelike surface in null coordinates represented by \eqref{eq:superficie}, we have the identity
\begin{equation}\label{eq:determinante}
\cosh^4\varphi\,\bigl(g_{11}(n)g_{22}(n)-g_{12}(n)^2\bigr)
=-g_{12}(f)\bigl(g_{12}(f)+2\varphi_x\varphi_y\bigr).
\end{equation}
At each point,
\begin{align}
\rank dn=2 &\quad\Longleftrightarrow\quad g_{11}(n)g_{22}(n)-g_{12}(n)^2>0,\label{eq:posto2}\\
\rank dn=1 &\quad\Longleftrightarrow\quad g_{12}(f)+2\varphi_x\varphi_y=0.\label{eq:posto1}
\end{align}
\end{lemma}

\section{Minimal surfaces and geodesic projection}
\label{sec:minimalidade}

The relationship between minimality and the evolution function depends on the rank of the projection. We first derive the minimal surface system, valid at every point, and then study regions of rank two and regions of rank one.

\subsection{The minimal surface system and a criterion in regions of regular projection}

By \eqref{eq:gauss} and \eqref{eq:H-nulo}, in null coordinates we have
\[
H=0\quad\Longleftrightarrow\quad f_{xy}=-g_{12}(f)f.
\]

\begin{prop}\label{prop:sistema-minimo}
Let $f:U\subset\real^2\to\mathbb{S}^3_1(1)$ be a timelike immersion in null coordinates, written as in \eqref{eq:superficie}. Then $f$ is minimal if and only if
\begin{equation}\label{eq:sistema-minimo}
\begin{cases}
\varphi_{xy}+\sinh\varphi\cosh\varphi\,g_{12}(n)=0,\\[2pt]
n_{xy}+g_{12}(n)\,n+
\tanh\varphi\,(\varphi_xn_y+\varphi_yn_x)=0.
\end{cases}
\end{equation}
\end{prop}

Under conditions \eqref{eq:sistema-nulo} and \eqref{eq:coef-misto}, Proposition~\ref{prop:sistema-minimo} holds at every point, including rank-one points. The component of the second equation along $n$ vanishes identically, since $\langle n_{xy},n\rangle=-g_{12}(n)$ and $\langle n_x,n\rangle=\langle n_y,n\rangle=0$. Thus the second equation is tangent to $\base$.

\begin{lemma}\label{lem:evolucao}
Every timelike immersion of the form \eqref{eq:superficie} in null coordinates satisfies
\begin{equation}\label{eq:evolucao}
\varphi_{xy}+\sinh\varphi\cosh\varphi\,g_{12}(n)
=\frac{h_{12}N^0}{\cosh\varphi}.
\end{equation}
\end{lemma}
\begin{proof}
Since $f^0=\sinh\varphi$, we have $(f^0)_{xy}=\cosh\varphi\,\varphi_{xy}
+\sinh\varphi\,\varphi_x\varphi_y.$
The temporal component of \eqref{eq:gauss} gives $(f^0)_{xy}=-g_{12}(f)\sinh\varphi+h_{12}N^0$. Substituting the expression for $g_{12}(f)$ from \eqref{eq:coef-misto}, canceling the terms containing $\sinh\varphi\,\varphi_x\varphi_y$, and dividing by $\cosh\varphi$ yields \eqref{eq:evolucao}.
\end{proof}

\begin{theor}\label{thm:criterio}
Let $f:U\subset\real^2\to\mathbb{S}^3_1(1)$ be a timelike immersion in null coordinates, written as in \eqref{eq:superficie}. On any region of regular projection, the surface is minimal if and only if
\begin{equation}\label{eq:criterio}
\varphi_{xy}=-\sinh\varphi\cosh\varphi\,
g_{12}(n).
\end{equation}
Consequently, given $n$ and $\varphi$ with $\rank dn=2$, conditions \eqref{eq:sistema-nulo}, \eqref{eq:coef-misto}, and \eqref{eq:criterio} characterize precisely the minimal immersions obtained by reconstruction via \eqref{eq:superficie}.
\end{theor}
\begin{proof}
By Lemma~\ref{lem:normal-temporal}, $N^0\ne0$ in a region of regular projection. Lemma~\ref{lem:evolucao} then shows that \eqref{eq:criterio} is equivalent to $h_{12}=0$, which by \eqref{eq:H-nulo} is equivalent to minimality. The statement about reconstruction follows from Corollary~\ref{cor:reconstrucao} and this equivalence.
\end{proof}

\begin{rema}\label{rem:posto-um}
In a rank-one region, Lemma~\ref{lem:normal-temporal} gives $N^0=0$. Thus \eqref{eq:evolucao} reduces to
\[
\varphi_{xy}=-\sinh\varphi\cosh\varphi\,g_{12}(n)
=\tanh\varphi\,\varphi_x\varphi_y,
\]
regardless of minimality. The last equality follows from \eqref{eq:posto1} and \eqref{eq:coef-misto}. Hence the hypothesis $\rank dn=2$ in Theorem~\ref{thm:criterio} cannot be removed; see Example~\ref{ex:loxodromica}. In a rank-one region, minimality is characterized by the condition $k_g=0$ in Proposition~\ref{prop:minimal-posto-um}.
\end{rema}

\subsection{Rank-one projection and the interior of the projected image}
\label{sec:curva}

In a rank-one region, the projection locally traces a curve on the unit sphere. The geodesic fibers over this curve generate the surface, and the geodesic curvature of the projected curve determines minimality.

\begin{lemma}\label{lem:regrada}
Let $f:U\subset\real^2\to\mathbb{S}^3_1(1)$ be a timelike immersion. On an open set where $n=\pr\circ f$ has rank one, there are local coordinates $(r,u)$ in which
\begin{equation}\label{eq:cilindro}
X(r,u)=\sinh r\,\partial_0+\cosh r\,\gamma(u),
\end{equation}
with $\gamma$ parametrized by arc length. The curves with $u$ fixed are timelike geodesics orthogonal to the spherical leaves. Conversely, if the projected image of an open set lies in a regular curve, then $dn$ has rank one on that open set.
\end{lemma}

We now express the mean curvature of the ruled surface in terms of the geodesic curvature of the projected curve.

\begin{prop}\label{prop:minimal-posto-um}
Let $\gamma$ be a curve in $\base$ parametrized by arc length. The ruled surface \eqref{eq:cilindro} is timelike. It is minimal if and only if $\gamma$ is a geodesic in $\base$. In this case, $X$ is totally geodesic in $\mathbb{S}^3_1(1)$. For the normal $N=\gamma\times\gamma'$ and the signed geodesic curvature $k_g$ of $\gamma$, the fundamental forms are
\begin{equation}\label{eq:formas-curva}
ds^2(X)=-dr^2+\cosh^2r\,du^2
\quad \text{and} \quad \II(X)=\cosh r\,k_g(u)\,du^2.
\end{equation}
In particular,
\[
H(X)=\frac{k_g(u)}{2\cosh r}\quad \text{and} \quad K(X)=1.
\]
\end{prop}

The rank-one analysis gives a rigidity criterion for the geodesic projection. If the projected image of a connected minimal timelike surface $S=(U,f)$ has empty interior, then $S$ is totally geodesic. That is, $f(U)$ is contained in the intersection $W\cap\mathbb S^3_1(1)$, where $W$ is a timelike hyperplane through the origin in $\mathbb R^4_1$. For a surface contained in such a section, the projected image has empty interior precisely when $W$ contains the fixed timelike vector $\partial_0$. Indeed, when $\partial_0\in W$, the projected image lies in the great circle $W\cap\mathbb S^2$. When $\partial_0\notin W$, a constant unit normal to $W$ has nonzero temporal component, so Lemma~\ref{lem:normal-temporal} gives rank two everywhere.

\begin{theor}\label{thm:interior}
Let $S=(U,f)$ be a minimal timelike surface in $\mathbb{S}^3_1(1)$. If $S$ is not totally geodesic, the image of its geodesic projection has nonempty interior in $\base \subset \rest$.
\end{theor}
\begin{proof}
Since $dn$ has rank one or two, it suffices to rule out rank one throughout the domain. In that case, Lemma~\ref{lem:regrada} and Proposition~\ref{prop:minimal-posto-um} would imply that the second fundamental form vanishes at every point. The surface would then be totally geodesic, contrary to the hypothesis. At a rank-two point, the inverse function theorem gives an open subset of the image.
\end{proof}

\subsection{Minimal surfaces with orthogonal projected null directions}
\label{sec:ortogonalidade}

Orthogonality of the projected directions in null coordinates corresponds to $g_{12}(n)=0$. For a minimal surface, this condition forces the projected metric to have a curvature incompatible with that of the unit sphere.

\begin{theor}\label{thm:obstrucao}
There is no minimal timelike immersion $f:U\subset\real^2\to\mathbb{S}^3_1(1)$, with $U$ a nonempty open set carrying null coordinates $(x,y)$, for which $g_{12}(n)=0$
throughout $U$.
\end{theor}
\begin{proof}
Suppose such an immersion exists. By Lemma~\ref{lem:primeira-forma}, $\varphi_x$ and $\varphi_y$ do not vanish. Conditions \eqref{eq:sistema-nulo} then give $g_{11}(n)>0$ and $g_{22}(n)>0$. Since $g_{12}(n)=0$, the projection has rank two. Theorem~\ref{thm:criterio} implies that $\varphi_{xy}=0$. Thus, on a sufficiently small rectangle, we can write
\[
\varphi(x,y)=A(x)+B(y).
\]
Since $A'=\varphi_x$ and $B'=\varphi_y$ do not vanish, $\xi=A(x)$ and $\zeta=B(y)$ are local coordinates. In these coordinates, the null equations and the condition $g_{12}(n)=0$ give
\[
n^*\sigma=\sech^2(\xi+\zeta)\,(d\xi^2+d\zeta^2).
\]
For a conformal metric $\lambda^2(d\xi^2+d\zeta^2)$, the curvature is
\[
K=-\lambda^{-2}\bigl((\log\lambda)_{\xi\xi}+(\log\lambda)_{\zeta\zeta}\bigr).
\]
Taking $\lambda=\sech(\xi+\zeta)$, we have $\log\lambda=-\log\cosh(\xi+\zeta)$, so
\[
(\log\lambda)_{\xi\xi}=(\log\lambda)_{\zeta\zeta}=-\sech^2(\xi+\zeta),
\]
and therefore
\[
K(n^*\sigma)=-\cosh^2(\xi+\zeta)\bigl(-2\sech^2(\xi+\zeta)\bigr)=2.
\]
On the other hand, $n$ is a local diffeomorphism onto an open subset of the unit sphere, so $n^*\sigma$ must have curvature one. This contradiction proves the claim.
\end{proof}

\begin{rema}
Theorem~\ref{thm:obstrucao} concerns the directions obtained by projecting the null coordinate directions of the surface. One can still choose orthogonal or isothermal coordinates on the sphere itself in regions of regular projection.
\end{rema}

\section{Examples}
\label{sec:exemplos}

The first two examples illustrate rank-one projection for a minimal surface and for a surface with nonzero mean curvature. The third gives a minimal surface whose projection has variable rank.

\begin{example}[Projection onto a great circle]
Consider the spherical geodesic $\gamma(u)=(0,\cos u,\sin u,0)$. The parametrization
\[
X(\varphi,u)=(\sinh \varphi,\cosh \varphi\cos u,\cosh \varphi\sin u,0)
\]
describes a totally geodesic surface in $\mathbb{S}^3_1(1)$. Each section with $\varphi$ constant projects onto the same great circle. We use the null coordinates $(x,y)$ defined by
\[
x+y=\arctan(\sinh \varphi),\quad x-y=u.
\]
Then
\[
ds^2(X)=-4\sec^2(x+y)\,dx\,dy,
\quad \varphi=\arsinh(\tan(x+y)),
\]
on the domain $|x+y|<\pi/2$. Since $n=\gamma(x-y)$, we have $g_{12}(n)=-1$ and
\[
\varphi_{xy}=\sinh\varphi\cosh\varphi.
\]
The surface is minimal by Proposition~\ref{prop:minimal-posto-um}.
\end{example}

\begin{example}[Projection onto a loxodrome]\label{ex:loxodromica}
Fix $0<\alpha<\pi/2$ and take $u\in I=(0,\pi/(2\cos\alpha))$. In spherical coordinates with colatitude $\theta$ and longitude $\lambda$, the curve $\gamma$ given by
\[
\theta(u)=u\cos\alpha,
\quad
\lambda(u)=\tan\alpha\,\log\tan\bigl(\theta(u)/2\bigr),
\]
is a loxodrome parametrized by arc length, since $\theta'=\cos\alpha$ and $\sin\theta\,\lambda'=\sin\alpha$. Its tangent makes a constant angle $\alpha$ with the meridians, and its signed geodesic curvature is $k_g=\sin\alpha\cot\theta$. Unlike a small circle, whose geodesic curvature is constant, the loxodrome has nonconstant geodesic curvature, so the mean curvature below depends on both coordinates.

The surface $X\colon\mathbb R\times I\subset\mathbb R^2\to\mathbb{S}^3_1(1)$ given by \eqref{eq:cilindro} has rank-one projection. Its spherical sections are homothetic copies of $\gamma$ and meet the meridians of each leaf at the same angle $\alpha$. By Proposition~\ref{prop:minimal-posto-um},
\[
H(X)=\frac{\sin\alpha\cot\theta(u)}{2\cosh r}\ne0.
\]
In the null coordinates defined by $\arctan(\sinh r)=x+y$ and $u=x-y$, we have $g_{12}(n)=-1$ and $\varphi_{xy}=\sinh\varphi\cosh\varphi$, where $\varphi=r$. The scalar equation \eqref{eq:criterio} holds, and the surface has nonzero mean curvature, as described in Remark~\ref{rem:posto-um}.
\end{example}

\begin{example}[A flat minimal surface with variable-rank projection]\label{ex:flat}
Consider the immersion $f\colon\mathbb R^2\to\mathbb{S}^3_1(1)$ given by
\[
f(t,u)=\frac1{\sqrt2}
\bigl(\sinh t,\cosh t,\cos u,\sin u\bigr).
\]
This is a hyperbolic cylinder. With respect to the unit normal
\[
N(t,u)=\frac1{\sqrt2}
\bigl(\sinh t,\cosh t,-\cos u,-\sin u\bigr),
\]
the fundamental forms are
\[
ds^2(f)=\frac12(-dt^2+du^2) \quad \text{and} \quad
\II(f)=\frac12(dt^2+du^2).
\]
Thus $[h^{i}_{j}]=\operatorname{diag}(-1,1)$, $H(f)=0$ and $K(f)=0$. The surface is nowhere totally geodesic.

Taking $t=x+y$ and $u=x-y$ gives null coordinates with $g_{12}(f)=-1$. The functions in the geodesic representation are
\[
\varphi=\arsinh\left(\frac{\sinh t}{\sqrt2}\right)\quad \text{and} \quad
n=\frac{1}{\sqrt{1+\cosh^2t}}(0,\cosh t,\cos u,\sin u).
\]
Differentiating, we obtain
\[
\begin{aligned}
n_t &= \frac{\sinh t}{(1+\cosh^2t)^{3/2}}\,(0,1,-\cosh t\cos u,-\cosh t\sin u),\\
n_u &= \frac{1}{\sqrt{1+\cosh^2t}}\,(0,0,-\sin u,\cos u).
\end{aligned}
\]
Hence $\rank dn=2$ for $t\neq0$ and $\rank dn=1$ on the line $t=0$, that is, $x+y=0$. This agrees with Lemma~\ref{lem:normal-temporal}, since $N^0=\sinh t/\sqrt2$. The projected image is
\[
n(\real^2)=\{n\in\base:\ 1/\sqrt2\le n^1<1\},
\]
which has nonempty interior, in accordance with Theorem~\ref{thm:interior}. Since $n(t,u)=n(-t,u)$, the line $t=0$ is mapped onto the boundary circle $n^1=1/\sqrt2$, and the geodesic projection has a fold singularity along this line.
\end{example}

\end{document}